\documentclass[12pt, a4paper]{amsart}
\usepackage{graphicx} 
\usepackage{amsthm}
\usepackage{amssymb}
\usepackage{amsmath}
\usepackage{placeins}
\usepackage{float} 
\usepackage{tikz}
\usepackage[colorlinks=true, allcolors=blue]{hyperref}
\newcounter{theorem}
\numberwithin{theorem}{section}
\numberwithin{equation}{section}
\newtheorem{thm}[theorem]{Theorem}
\newtheorem*{thm*}{Theorem \thesubsection}
\newtheorem{lemma}[theorem]{Lemma}
\newtheorem{prop}[theorem]{Proposition}
\newtheorem{cor}[theorem]{Corollary}
\newtheorem*{lemma*}{Lemma \thesubsection}
\newtheorem*{prop*}{Proposition \thesubsection}
\newtheorem*{cor*}{Corollary \thesubsection}
\theoremstyle{definition}

\newtheorem*{definition*}{Definition \thesubsection}

\newtheorem*{example*}{Example \thesubsection}
\theoremstyle{remark}
\newtheorem{remark}[theorem]{Remark}
\newtheorem*{remark*}{Remark \thesubsection}

\hypersetup{
  pdftitle={On the Support Genus of Legendrian Positive Torus Knots},
  pdfauthor={Csaba Daniel Farkas}
}
\def\sideremark#1{\ifvmode\leavevmode\fi\vadjust{\vbox to0pt{\vss
 \hbox to 0pt{\hskip\hsize\hskip1em
 \vbox{\hsize3cm\tiny\raggedright\pretolerance10000
  \noindent #1\hfill}\hss}\vbox to8pt{\vfil}\vss}}}%
                        
\title{On the Support Genus of Legendrian Positive Torus Knots}
\author{Csaba Daniel Farkas}

\begin{document}

\maketitle

\begin{abstract}
We establish an obstruction to a Legendrian knot in
$(S^3,\xi_{\mathrm{std}})$ having support genus zero
in terms of its classical invariants. More precisely,
we show that every such knot $K$ satisfies
$\operatorname{tb}(K)+|\operatorname{rot}(K)|\leq -1$.
We further show that every knot type admitting a positive
matched diagram has a planar Legendrian representative
with classical invariants $(-1,0)$.
For Legendrian simple knot types, the existence of such
a representative, together with the above obstruction,
completely characterizes the representatives of support
genus zero. As an application, we determine the support
genus of all Legendrian representatives of several
families of positive torus knots.
\end{abstract}

\section{Introduction}The support genus of a Legendrian knot is the minimal genus of a page of a supporting open book containing the knot such that the contact framing and the page framing agree. While every Legendrian knot can be realized on such a page, its support genus is often difficult to determine.

Onaran \cite{Onaran2010} showed that a Legendrian knot $L$ in $(S^3,\xi_{\mathrm{std}})$ of support genus zero must have negative Thurston–Bennequin invariant. We strengthen this result by showing that every such knot satisfies $\mathrm{tb}(L)+|\mathrm{rot}(L)|\leq -1$. In particular, we recover the obstruction obtained by Li and Wang for Legendrian right-handed trefoils using different methods \cite{li2011supportgenuscertainlegendrian}.

\begin{thm}\label{thm::obstruction}
        If a Legendrian knot $K$ in $(S^3,\xi_{\text{std}})$ has support genus $0$, then $$\operatorname{tb}(K)+|\operatorname{rot}(K)|\leq -1.$$
\end{thm}

Combined with Legendrian simplicity, this obstruction provides a criterion for determining all representatives of a given knot type having support genus zero.

\begin{cor}\label{cor:simple}
Let $\mathcal{K}$ be a Legendrian simple knot type admitting a 
Legendrian representative $K_{-1,0}$ with $\mathrm{tb}(K_{-1,0})=-1, \mathrm{rot}(K_{-1,0})=0.$
If $\mathrm{sg}(K_{-1,0})=0$, then for every Legendrian 
representative $K$ of $\mathcal{K}$,
\[
    \mathrm{sg}(K)=0
    \quad\Longleftrightarrow\quad
    \mathrm{tb}(K)+|\mathrm{rot}(K)|\leq -1.
\]
\end{cor}

\begin{proof}
The forward implication follows from Theorem \ref{thm::obstruction}. Conversely, 
by Legendrian simplicity, any Legendrian representative $K$ 
satisfying $\mathrm{tb}(K)+|\mathrm{rot}(K)|\leq -1$ is obtained 
from $K_{-1,0}$ by a sequence of stabilizations. Since 
stabilization does not increase the support genus \cite{Onaran2010}, we have 
$\mathrm{sg}(K)=0$.
\end{proof}

It is therefore natural to ask which knot types admit a Legendrian representative with support genus zero and classical invariants \(\operatorname{tb}=-1\) and \(\operatorname{rot}=0\). The following theorem provides a sufficient diagrammatic condition.

\begin{thm}\label{thm::matched-diagrams}
Let $\mathcal{K}$ be a knot type admitting a positive
matched diagram. Then there exists a Legendrian
representative $K$ of $\mathcal{K}$ in
$(S^3,\xi_{\mathrm{std}})$ satisfying
\[
    \operatorname{tb}(K)=-1,\qquad
    \operatorname{rot}(K)=0,\qquad
    \operatorname{sg}(K)=0.
\]
\end{thm}

The significance of Theorem~\ref{thm::matched-diagrams} is
that, for a Legendrian simple knot type admitting a
positive matched diagram, the entire region
$
    \operatorname{tb}(K)+|\operatorname{rot}(K)|\leq -1
$
is realized by Legendrian representatives of support
genus zero. Indeed, once a planar representative
with classical invariants $(-1,0)$ has been
constructed, all remaining representatives in this
region are obtained by stabilization, as in
Corollary~\ref{cor:simple}.

For a discussion of positive matched diagrams,
see Section \ref{sec::prelimMatchings}. We now turn to positive torus
knots $T(p,q)$, where $p,q>1$ are coprime integers.
Using an explicit genus-one open book construction
and applying Theorem~\ref{thm::matched-diagrams}, we obtain
the following proposition.

\begin{prop}\label{prop::ptk}
The unique Legendrian representative $L_{\max}$ of 
$T(p,q)$ with maximal Thurston--Bennequin invariant satisfies
$
    \mathrm{sg}(L_{\max})\leq 1.
$
Furthermore, for each of the positive torus knots
$
    T(2,2k+1), T(3,4), T(3,5),
$
where $k\geq 1$, the Legendrian representative $K_{-1,0}$ 
with classical invariants
$
    \mathrm{tb}(K_{-1,0})=-1, 
    \mathrm{rot}(K_{-1,0})=0
$
has support genus zero.

\end{prop}

Combining Proposition \ref{prop::ptk} with Theorem \ref{thm::obstruction} and Corollary \ref{cor:simple}, we obtain our main classification result.

\begin{thm}\label{thm::ptk}
Every Legendrian representative \(K\) of a positive torus knot \(T(p,q)\) satisfies \(\operatorname{sg}(K)\leq 1\). If $$\operatorname{tb}(K)+|\operatorname{rot}(K)|> -1,$$ then the support genus is one. Furthermore, for $T(2,2k+1), T(3,4), T(3,5)$,  $$\operatorname{sg}(K)=
\begin{cases}
0, & \text{if } \operatorname{tb}(K)+|\operatorname{rot}(K)|\leq -1,\\
1, & \text{if } \operatorname{tb}(K)+|\operatorname{rot}(K)|> -1.
\end{cases}$$

\end{thm}
The genus-one upper bound for Legendrian
representatives of $T(2,2k+1)$ was previously
established by Li and Wang \cite{li2011supportgenuscertainlegendrian} and
Avdek \cite[Theorem~5.2]{Avd13}.
Li and Wang also completely determined the support
genera of Legendrian right-handed trefoils.
Our classification extends their result to $T(2,2k+1), T(3,4), T(3,5)$.

After the completion of the first version of this
paper, Stenhede \cite{Ste26} announced a proposed
proof that every Legendrian link in a closed,
cooriented contact three-manifold has support genus
at most one. We nevertheless retain our explicit
construction for positive torus knots, which is
independent of this more general result.

\begin{figure}[htbp]
    \centering
    \includegraphics[width=0.95\textwidth]{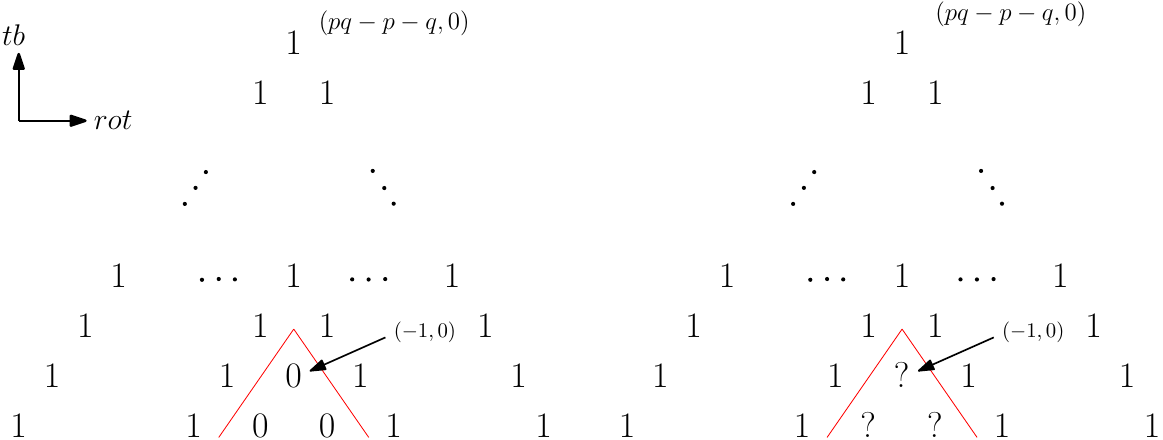}
    \caption{Mountain range diagrams for Legendrian
representatives of positive torus knots. The left
diagram corresponds to $T(2,2k+1)$, $T(3,4)$ and
$T(3,5)$, while the right diagram corresponds to
all remaining positive torus knots. The numbers
denote the support genera of the corresponding
Legendrian representatives, and question marks
indicate values not determined by our results.}
    \label{fig:mountain-range}
\end{figure}

The results above are illustrated in Figure \ref{fig:mountain-range}.

For the remaining positive torus knots, it remains open whether the Legendrian representative with \(\operatorname{tb}=-1\) and \(\operatorname{rot}=0\) has support genus zero.

\section{Preliminaries}
\subsection{Matched diagrams}\label{sec::prelimMatchings}

\begin{figure}[ht]
    \centering
    \includegraphics[width=0.65\textwidth]{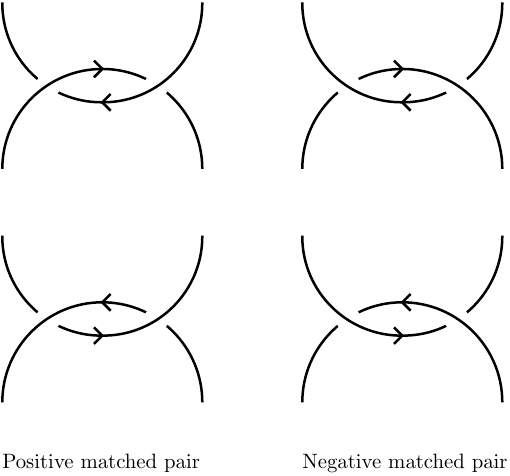}
    \caption{Positive and negative matched pairs.}
    \label{fig:matchedpairs}
\end{figure}

We recall the notion of a matched diagram following
Duzhin and Shkolnikov \cite{DS14}. A knot diagram is called
\emph{matched} if its crossings can be partitioned into
pairs of the form shown in Figure~\ref{fig:matchedpairs}, occurring in disjoint local disks.
Such pairs are called \emph{matched pairs}, and a knot
admitting a matched diagram is called \emph{bipartite}.

\begin{figure}[ht]
    \centering
    \includegraphics[width=0.45\textwidth]{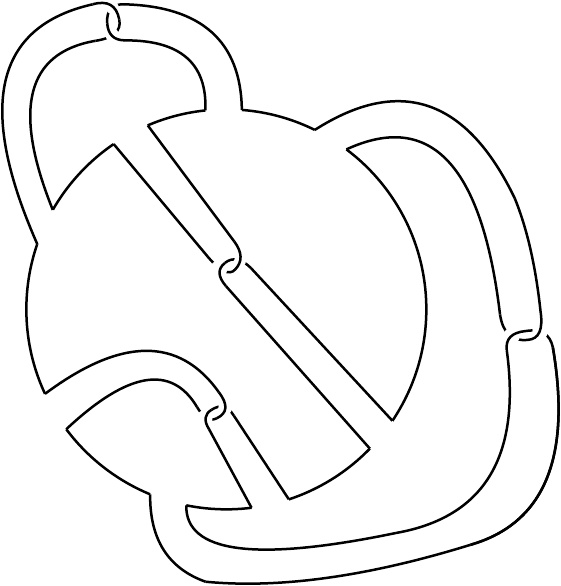}
    \caption{A positive matched diagram.}
    \label{fig::examplePosMatch}
\end{figure}

We call a matched pair positive (respectively,
negative) if both of its crossings are positive
(respectively, negative). A matched diagram consisting
entirely of positive matched pairs is called a
\emph{positive matched diagram}. An example of a positive matched diagram is shown in Figure \ref{fig::examplePosMatch}. We now show that several families of positive torus knots admit such diagrams.  


  We adopt the rational-tangle convention of Kauffman and Lambropoulou \cite{KL03} and write
\[
[a_1,\ldots,a_n]
=a_1+\cfrac{1}{a_2+\cfrac{1}{\ddots+\cfrac{1}{a_n}}}.
\]
    
  \begin{lemma}\label{lem::t2}
      The positive torus knots \(T(2,2k+1)\) admit positive matched diagrams.
  \end{lemma} 
\begin{proof}
Let \(K(p/q)\) denote the numerator closure of the rational tangle with fraction \(p/q\). Clearly, $T(2,2k+1)=K((2k+1)/1)$ (see Figure \ref{fig::t22kp1}). By Schubert's classification of rational knots \cite[Theorem 2]{KL03}, $K((2k+1)/1)\cong K((2k+1)/(-2k))$. A straightforward induction shows that\[
[\underbrace{-2,2,\ldots,-2,2}_{2k}]
=\frac{2k+1}{-2k}.\] 
The standard diagram of the numerator closure associated with this continued-fraction expansion consists of \(2k\) positive matched pairs. The case \(k=2\) is illustrated in Figure \ref{fig::t22kp1}. Hence \(T(2,2k+1)\) admits a positive matched diagram.

    \begin{figure}[ht]
    \centering
    \includegraphics[width=0.85\textwidth]{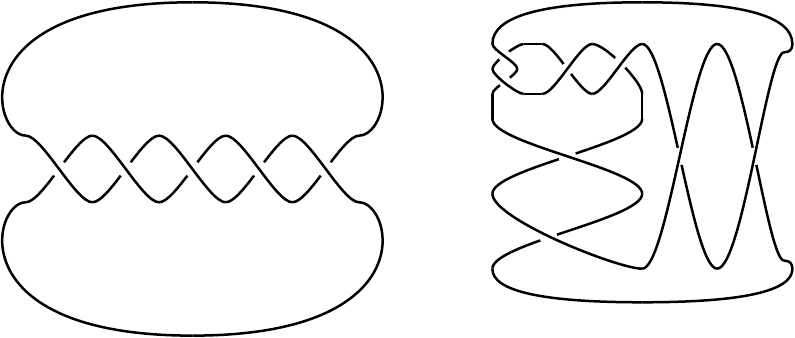}
    \caption{Two rational presentations of the torus knot
$T(2,5)$: the rational knot $K(5/1)$ (left) and the
rational knot $K(5/(-4))$ corresponding to the continued
fraction $[-2,2,-2,2]$ (right), yielding a positive
matched diagram.}
    \label{fig::t22kp1}
\end{figure}

\end{proof}

  \begin{lemma}\label{lem::t3q}
      The positive torus knots \(T(3,4)\) and \(T(3,5)\) admit positive matched diagrams.
  \end{lemma} 
  \begin{proof}

Recall the pretzel representations
\cite[Theorem 2.4]{KL07}
\[
    T(3,4)=P(-2,3,3), \qquad
    T(3,5)=P(-2,3,5).
\]

In our rational-tangle convention, these yield the Montesinos presentations
\[
\begin{aligned}
T(3,4)&=M\left(\frac12,-\frac13,-\frac13\right)\cong M\left(-\frac32,\frac23,\frac23\right)\\[5pt]
T(3,5)&=M\left(\frac12,-\frac13,-\frac15\right)\cong M\left(-\frac32,\frac23,\frac45\right).
\end{aligned}
\]
 The latter isotopies are obtained by transferring integer twists between the constituent rational tangles \cite[Section 5.1]{LL16}.

The corresponding fractions admit the following even continued-fraction expansions:

$$-\frac32=[-2,2],
\frac23=[0,2,-2],
\frac45=[0,2,-2,2,-2].
$$

The standard rational-tangle diagrams associated with
these expansions consist entirely of positive matched
pairs. The resulting positive matched diagram of
$T(3,4)$ is shown in Figure~\ref{fig::t3qmontesinos}.
A positive matched diagram of $T(3,5)$ is obtained
analogously by replacing the rightmost rational tangle
with the one corresponding to $[0,2,-2,2,-2]$, which
introduces two additional positive matched pairs.
This completes the proof.

    \begin{figure}[ht]
    \centering
    \includegraphics[width=0.85\textwidth]{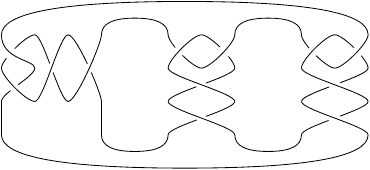}
    \caption{A positive matched diagram of the torus knot
$T(3,4)$, obtained from the Montesinos presentation
$M(-3/2,2/3,2/3)$ using the continued-fraction
expansions $[-2,2]$, $[0,2,-2]$ and $[0,2,-2]$,
respectively.}
    \label{fig::t3qmontesinos}
\end{figure}

\end{proof}

\section{Proofs of the main results}
\subsection{Classical invariants on planar pages}
Throughout this section, let $D_d$ denote a compact connected
oriented surface of genus zero with $d$ boundary components.
We fix a distinguished boundary component of $D_d$, which
we call the outer boundary. An essential simple closed curve
$\gamma \subset D_d$ is said to be positively oriented if it
is oriented as a boundary component of the closure of the
component of $D_d \setminus \gamma$ containing the outer
boundary. Equivalently, viewing $D_d$ as a disk with holes,
$\gamma$ is oriented clockwise around the holes it encloses.

\begin{lemma}
\label{lemma:factorization}
Let $(D_d,\phi)$ be a planar open book supporting $(S^3,\xi_{\text{std}})$. Then $\phi$ admits a positive factorization consisting of exactly $d-1$ right-handed Dehn twists.
\end{lemma}

\begin{proof}
By Wendl's theorem \cite{Wen10}, the standard
Stein filling $B^4$ of $(S^3,\xi_{\mathrm{std}})$
admits an allowable Lefschetz fibration with
fiber $D_d$ inducing the given planar open book.
In particular, $\phi$ admits a factorization
into positive Dehn twists.

Let $k$ denote the number of Dehn twists in
this factorization. Computing the Euler
characteristic of the total space, we obtain
$
    1=\chi(B^4)=\chi(D_d)+k=2-d+k.$ 
    Hence $k=d-1$, as claimed.
\end{proof}

\begin{figure}[h]
    \centering
    \includegraphics[width=0.85\textwidth]{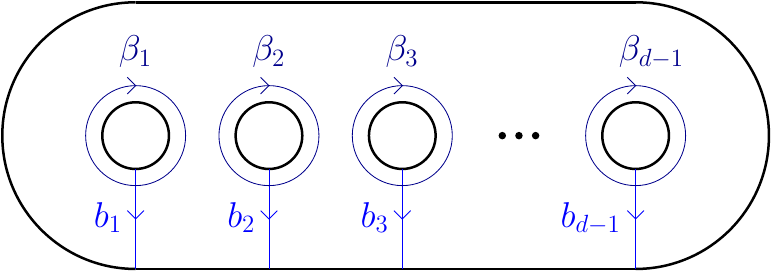}
    \caption{A basis for $D_d$.}
    \label{fig::basis}
\end{figure}

\begin{prop}\label{prop::flas}
Let $(D_d,\phi)$ be a planar open book supporting
$(S^3,\xi_{\mathrm{std}})$. Let $\phi=D^+_{\alpha_{d-1}}\circ\cdots\circ D^+_{\alpha_1}$ be a positive factorization into $d-1$ right-handed Dehn twists, where each $\alpha_i$ is an essential positively oriented closed curve. Then 
$[\alpha_1],\ldots,[\alpha_{d-1}]$ is a $\mathbb Z$-basis of $H_1(D_d;\mathbb Z)$.

Let $K$ be an essential simple closed curve on a page, realized as a
Legendrian knot and positively oriented as above. Write $[K]=\sum_{i=1}^{d-1}x_i[\alpha_i]$. Then \begin{align}
\operatorname{tb}(K)=-\sum_{i=1}^{d-1}x_i^2,\qquad
\operatorname{rot}(K)=\sum_{i=1}^{d-1}x_i-1.
\end{align}

\end{prop}
\begin{proof}

Since $H_1(D_d;\mathbb{Z})$ has rank $d-1$, it suffices to show that each essential simple closed curve on a page is homologous to a linear combination of $[\alpha_1],\ldots,[\alpha_{d-1}]$. Let $L$ be an arbitrary simple closed curve in $D_d$. Consider a basis $\beta_1,\cdots,\beta_{d-1}$ of $H_1(D_d)$ of positively oriented simple closed curves, each parallel to a boundary component; let $b_1,\cdots, b_{d-1}$ be its dual basis in $H_1(D_d, \partial D_d)$, so that we have $\beta_i\cdot b_j=\delta_{ij}$. See Figure \ref{fig::basis}.

We apply the formula to compute the Thurston--Bennequin invariant of Durst--Kegel--Klukas \cite{Durst_2016}. Define the binary $(d-1)\times (d-1)$ matrix $A=(A_{ij})$ by $A_{ij}:=\alpha_j\cdot b_i$. Equivalently, the $j$-th column of $A$ records which inner boundary components are enclosed by $\alpha_j$. Thus, in $H_1(D_d)$, we have $\alpha_j=\sum_{k=1}^{d-1} A_{kj}\beta_k$. Thus $A_{kj}\in\{0,1\}$. Let $C=AA^T$, where $C_{ij}=\sum_{k=1}^{d-1}(\alpha_k\cdot b_j)(\alpha_k\cdot b_i)$. Here $C$ coincides with the matrix $C$ defined by Durst--Kegel--Klukas: notice that the formula in \cite[Remark 3.2]{Durst_2016} applies, since $\alpha_j\cdot \alpha_i=0$ for all pairs $i,j$. Let $z_L=(L\cdot b_i)_{i=1,\dots,d-1}$. Since every knot is nullhomologous in $S^3$, there exists an integer solution $y_L$ of $Cy_L=z_L$ \cite[Theorem 3.1]{Durst_2016}. Notice that from $AA^Ty=z$ it follows that $[L]$ is a linear combination of the columns of $A$, which represent the classes $[\alpha_i]$. Hence we conclude that $[\alpha_1],\cdots, [\alpha_{d-1}]$ is indeed a $\mathbb{Z}$--basis. Furthermore, by uniqueness of the coefficients, we have that $x=A^Ty_K$. By \cite[Theorem 3.1]{Durst_2016}, we have that $$\operatorname{tb}(K)=-\langle z_K, y_K\rangle=-\langle AA^Ty_K,y_K\rangle=-\langle A^Ty_K,A^Ty_K\rangle=-x\cdot x.$$

This finishes the proof of the Thurston--Bennequin invariant. We now turn to the rotation number using the formula of Durst--Kegel. Following Durst--Kegel \cite{durst2019computingrotationnumbersopen}, define $Q\in M_{2(d-1)\times 2(d-1)}$ by
$$Q=\begin{pmatrix}
0_{(d-1)\times(d-1)}&-A\\
-A^T&-A^TA-I_{d-1}
\end{pmatrix}.$$

Denote by $\mathbf{l},\mathbf{r}\in \mathbb{Z}^{2(d-1)}$ the vectors with 

\begin{align*}
    \mathbf{l}_j&=-(K\cdot b_j) \qquad \text{for } j\in \{1,\cdots, d-1\},\\
    \mathbf{l}_{d-1+j}&=-\sum_{i=1}^{d-1}(K\cdot b_i)(\alpha_j\cdot b_i) \qquad \text{for } j\in \{1,\cdots, d-1\},\\
    \mathbf{r}_j&=0 \qquad \text{for } j\in \{1,\cdots, d-1\},\\
    \mathbf{r}_{d-1+j}&=r(\alpha_j) \qquad \text{for } j\in \{1,\cdots, d-1\}.
\end{align*}

Now one considers the equation $Q\mathbf{a}=\mathbf{l}$ for $\mathbf{a} \in \mathbb{Z}^{2(d-1)}$. The existence of an integral solution for $\mathbf{a}$ is equivalent to $K$ being nullhomologous.
Then the invariant $\operatorname{rot}(K)$ is computed via
$$\operatorname{rot}(K)=r(K)-\langle \mathbf{a},\mathbf{r}\rangle.$$
Notice that by the uniqueness of coefficients, from the equation $Q\mathbf{a}=\mathbf{l}$ it follows that the last $d-1$ entries of $\mathbf{a}$ form the vector $x$. Hence the formula for $\operatorname{rot}(K)$ simplifies to $$\operatorname{rot}(K)=r(K)-\sum_{i=1}^{d-1} x_ir(\alpha_i)= e(K)-1-\sum_{i=1}^{d-1} x_i(e(\alpha_i)-1),$$ where we have used the identity $r(L)=e(L)-1$
from \cite[Lemma~2.3]{Far26}, with $e(L)$ denoting
the number of inner boundary components enclosed by $L$, i.e. if $L=\sum_i t_i\beta_i,$ then $e(L)=\sum_i t_i$. Since $e(K)=\sum x_i e(\alpha_i)$, we get that $$\operatorname{rot}(K)= -1 + \sum_{i=1}^{d-1} x_i.$$

\end{proof}

\begin{proof}[Proof of Theorem \ref{thm::obstruction}]

Consider a planar open book $(D_d,\phi)$ supporting $(S^3, \xi_{\text{std}})$, with $K$ lying on one of its pages. Consider a factorization $\phi=D^+_{\alpha_{d-1}}\circ\cdots\circ D^+_{\alpha_1}$ as in Lemma \ref{lemma:factorization}. Since the inequality is independent of the orientation of $K$, we may choose the orientation of $K$ so that $\operatorname{rot}(K)=|\operatorname{rot}(K)|$. Choose a distinguished outer boundary component for $D_d$, so that the orientation of $K$ coincides with the positive orientation of $K$ above.

Let $[K]=\sum_{i=1}^{d-1}x_i[\alpha_i]$ as in \ref{prop::flas}. Now from our Proposition \ref{prop::flas} we get 
\begin{align*}
    \operatorname{tb}(K)+|\operatorname{rot}(K)|=\operatorname{tb}(K)+\operatorname{rot}(K)&=-\sum_i x_i^2+\sum x_i-1\\
    &=-1-\sum_i (x_i^2-x_i)\leq -1,
\end{align*}

since $x_i^2-x_i\geq 0$ for integral $x_i$.

\end{proof}

\begin{remark}
The inequality in Theorem~\ref{thm::obstruction}
can also be deduced from the results of
Ghiggini, Golla and Plamenevskaya
\cite[Propositions~2.1 and~2.4]{GGP20}.

Suppose that $K$ lies on a page of a planar
open book supporting $(S^3,\xi_{\mathrm{std}})$.
Then the contact manifold obtained by Legendrian
surgery along $K$ also admits a planar supporting
open book.

Let $(X,J)$ be the Stein filling obtained by
attaching a Weinstein $2$-handle to $B^4$ along $K$,
and let $A$ be the generator of $H_2(X;\mathbb Z)$
obtained by capping off a Seifert surface for $K$
with the core of the attached handle. Then
\[
    A^2=\operatorname{tb}(K)-1,
    \qquad
    \langle c_1(J),A\rangle=\operatorname{rot}(K).
\]

By Wendl's theorem \cite{Wen10}, the filling $X$
admits, up to symplectic deformation, an allowable
Lefschetz fibration with planar fiber $P$.
Consequently, the class $A$ corresponds to a
nontrivial integral relation
\[
    \sum_{i=1}^{m} b_i[\alpha_i]=0
    \quad\text{in }H_1(P;\mathbb Z),
\]
where $\alpha_1,\ldots,\alpha_m$ are the vanishing
cycles, oriented coherently with the outer
boundary of $P$.

By \cite[Propositions~2.1 and~2.4]{GGP20},
we have
\[
    A^2=-\sum_{i=1}^{m}b_i^2,
    \qquad
    \langle c_1(J),A\rangle=\sum_{i=1}^{m}b_i.
\]

Since the fibration is allowable and the fiber
is planar, each $[\alpha_i]$ is a nonzero
nonnegative linear combination of the coherently
oriented boundary-parallel generators of
$H_1(P;\mathbb Z)$. Hence the relation must
contain both positive and negative coefficients.
It follows that
\[
    \sum_{i=1}^{m}b_i^2
    \geq \sum_{i=1}^{m}|b_i|
    \geq \left|\sum_{i=1}^{m}b_i\right|+2.
\]
Combining the above identities gives
\[
    \operatorname{tb}(K)+|\operatorname{rot}(K)|
    \leq -1,
\]
as desired.
\end{remark}

\subsection{Positive matched diagrams and planar realizations}
\begin{proof}[Proof of Theorem \ref{thm::matched-diagrams}]
Let \(D\) be a positive matched diagram of \(K\). Replacing each positive matched pair by two parallel strands connected by a chord, as illustrated in Figure \ref{fig::hopfbandmatched}, we obtain an embedded circle \(\gamma\subset \mathbb{R}^2\) together with a collection of pairwise disjoint chords $c_1,\ldots,c_n$ each lying either in the interior or in the exterior of \(\gamma\). See Figure \ref{fig::diag1} for an example.

\begin{figure}[h]
    \includegraphics[width=1\textwidth]{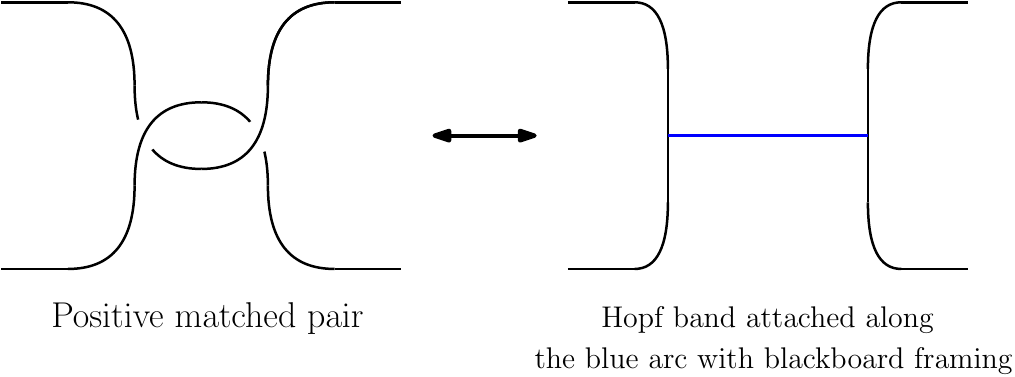}
    \caption{Realization of a positive matched pair by attaching
a positive Hopf band along the corresponding chord.}
    \label{fig::hopfbandmatched}
\end{figure}

Consider the annular open book \((A,D^+_a)\) supporting \((S^3,\xi_{\mathrm{std}})\), where \(a\) denotes the core curve of \(A\). Identify \(\gamma\) with \(a\) and realize the chords $c_1,\cdots,c_n$ on the corresponding sides of \(A\).

\begin{figure}[h]
    \includegraphics[width=1\textwidth]{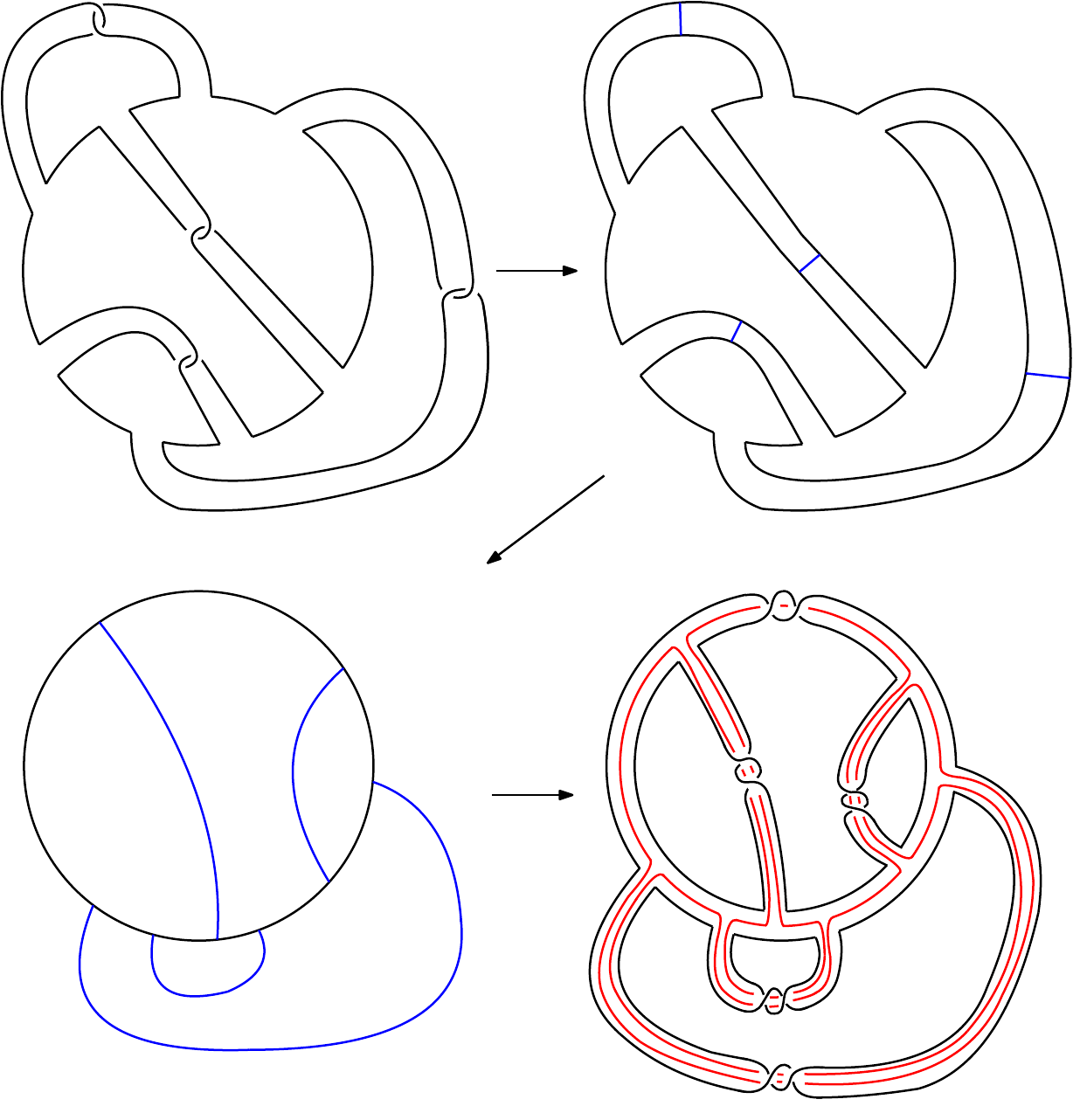}
    \caption{Construction of a planar page containing
$\mathcal{K}$ from a positive matched diagram.}
    \label{fig::diag1}
\end{figure}

Attach a positive Hopf band along each of the chords \(c_1,\ldots,c_n\), as illustrated in Figure \ref{fig::diag1}. To see that these attachments correspond to positive stabilizations, choose an innermost chord on either side of the annulus. The core of the corresponding band can be closed by an arc in the annulus avoiding both the twist region of the annulus and the attaching regions of the remaining bands. The corresponding positive Hopf band can therefore be deplumbed. Repeating this procedure, we recover the original annular open book \((A,D_a^+)\). Reversing this sequence yields a sequence of positive stabilizations, each attaching a \(1\)-handle along a single boundary component and thus preserving planarity. Thus, the resulting open
book $(\Sigma,\phi)$ is planar and supports
$(S^3,\xi_{\mathrm{std}})$.

By the local correspondence illustrated in
Figure~\ref{fig::hopfbandmatched}, the red curve in
Figure~\ref{fig::diag1} represents the knot type
$\mathcal{K}$.  Observe that each newly attached band is traversed by $K$ twice in opposite directions. Consequently,
the homology class of the original core curve is
preserved, i.e.,
\[
    [K]=[a]\in H_1(\Sigma;\mathbb{Z}).
\]

Since $K$ is homologically nontrivial in the planar surface \(\Sigma\), it can be Legendrian realized, which we again denote by $K$. Since $D_a^+$ is one of the Dehn twists in the
positive factorization of $\phi$ arising from the
above construction, Proposition~\ref{prop::flas}
immediately yields $\operatorname{tb}(K)=-1,\operatorname{rot}(K)=0.$
Furthermore, since $\Sigma$ is planar, we have
$\operatorname{sg}(K)=0$.
\end{proof}

\subsection{Support genera of positive torus knots}
We now turn to the proof of Theorem \ref{thm::ptk}.

\begin{figure}[h]
    \includegraphics[width=1\textwidth]{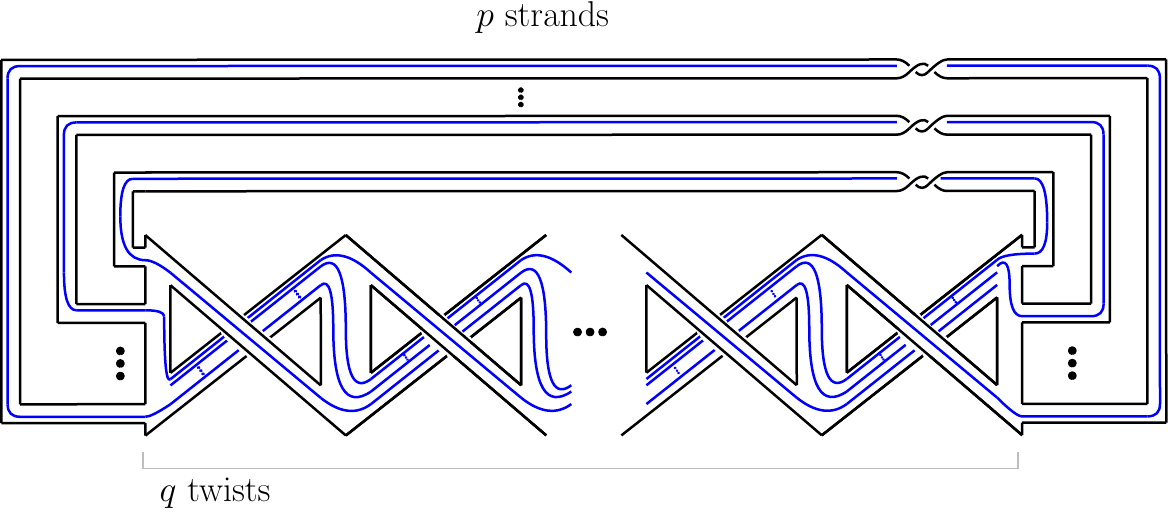}
    \caption{A genus-one page of an open book supporting \((S^3,\xi_{\mathrm{std}})\), containing a Legendrian representative of \(T(p,q)\) with maximal Thurston–Bennequin invariant.}
    \label{fig::torusKnotOB}
\end{figure}

\begin{figure}[h]

    \includegraphics[width=1.1\textwidth]{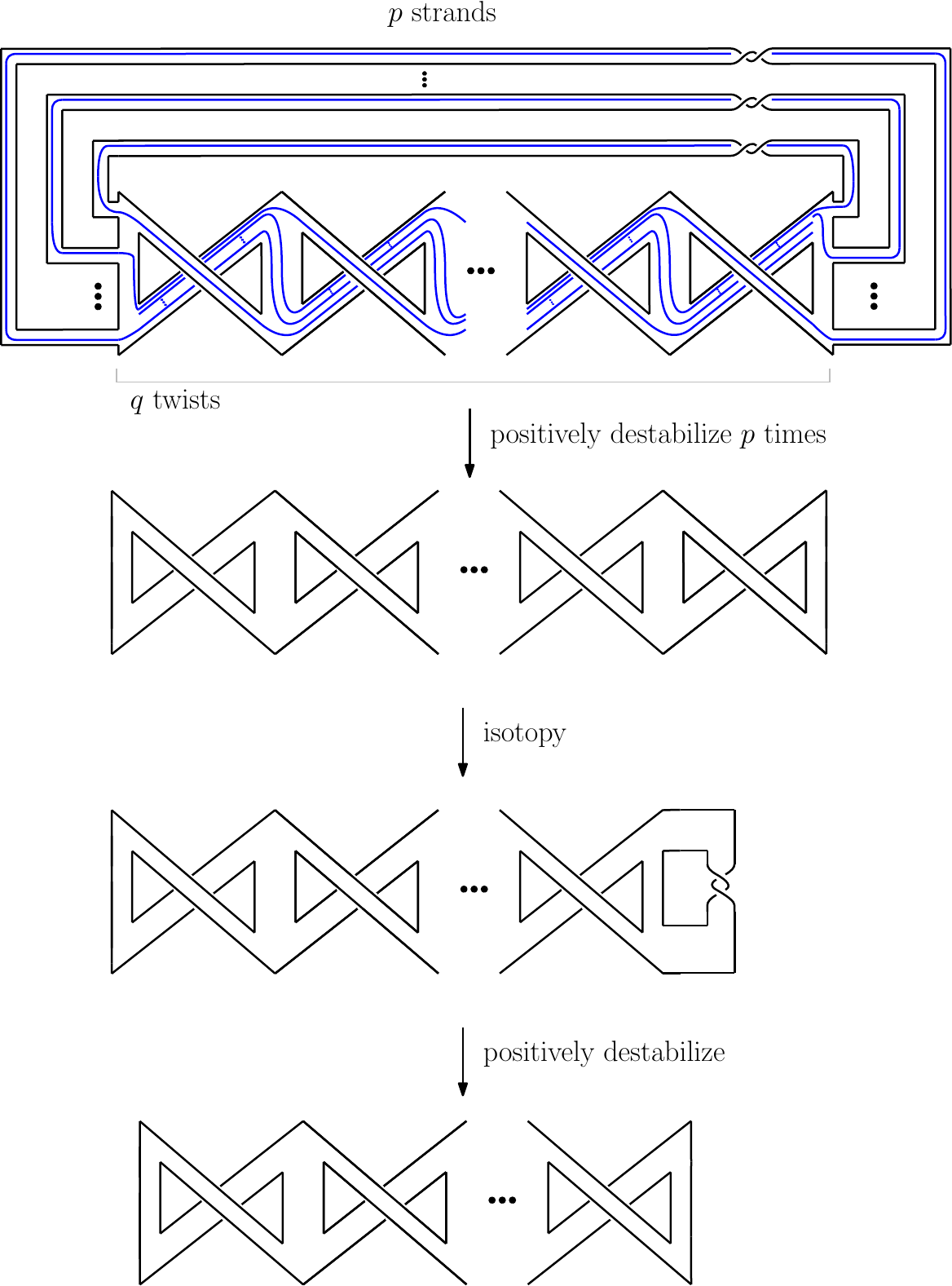}
    \caption{A sequence of positive destabilizations reducing the page of Figure \ref{fig::torusKnotOB} to a disk, thereby establishing that the open book supports \((S^3,\xi_{\mathrm{std}})\).}
    \label{fig::destab}
\end{figure}

\begin{proof}[Proof of Proposition \ref{prop::ptk}]
By the classification of Legendrian positive torus
knots \cite{etnyre2000knotscontactgeometry}, there is a unique Legendrian
representative $L_{\max}$ of $T(p,q)$ with maximal
Thurston--Bennequin invariant $\operatorname{tb}(L_{\max})=pq-p-q.$

Consider the surface $\Sigma$ depicted in Figure \ref{fig::torusKnotOB}.
The distinguished blue curve $L$ represents the
torus knot $T(p,q)$. Our construction is motivated
by that of Li and Wang \cite{li2011supportgenuscertainlegendrian}.

Figure \ref{fig::destab} shows a sequence of positive destabilizations
reducing $\Sigma$ to a disk. After the first $p$
destabilizations, the remaining surface is planar.
Reading the figure in the opposite direction, the
first of the $p$ stabilizations attaches a $1$-handle
along two distinct boundary components, increasing
the genus by one. The remaining $p-1$ handles are
attached along single boundary components and hence
preserve the genus. Thus, $\Sigma$ is a genus-one
page of an open book supporting $(S^3,\xi_{\mathrm{std}})$.

The curve $L$ intersects the co-core of a return
handle geometrically once and is therefore
homologically nontrivial. We may thus realize it
as a Legendrian knot on the page.
To compute its Thurston--Bennequin invariant,
consider a page push-off $L'$ of $L$.
The braid portion contributes $q(p-1)$ to the linking
number, while each of the $p$ twisted return bands
contributes $-1$. Hence
\[
    \operatorname{tb}(L)
    =\operatorname{lk}(L,L')
    =q(p-1)-p
    =pq-p-q.
\]
By the uniqueness of the maximal Thurston--Bennequin
representative, $L$ is Legendrian isotopic to
$L_{\max}$. In particular,
\[
    \operatorname{sg}(L_{\max})\leq 1.
\]

By Lemmas \ref{lem::t2} and \ref{lem::t3q} the knots $T(2,2k+1)$, $T(3,4)$ and $T(3,5)$ admit positive matched diagrams. By Theorem \ref{thm::matched-diagrams},
each of these knot types admits a Legendrian
representative with classical invariants
$\operatorname{tb}=-1$, $\operatorname{rot}=0$ and
support genus zero. By Legendrian simplicity, this
representative is Legendrian isotopic to $K_{-1,0}$.
This proves the second assertion.
\end{proof}

\begin{proof}[Proof of Theorem \ref{thm::ptk}]
By the classification of Legendrian positive torus knots
\cite{etnyre2000knotscontactgeometry}, every Legendrian representative $K$ of $T(p,q)$
is a stabilization of the unique representative $L_{\max}$ with
maximal Thurston--Bennequin invariant. Since stabilization does not increase the support genus, Proposition \ref{prop::ptk} implies that $
    \operatorname{sg}(K)
    \leq \operatorname{sg}(L_{\max}) \leq 1.$
If $\operatorname{tb}(K)+|\operatorname{rot}(K)|>-1$,
then by Theorem \ref{thm::obstruction} we have $\operatorname{sg}(K)\neq 0$,
and hence $\operatorname{sg}(K)=1$.

For the positive torus knots $T(2,2k+1)$, $T(3,4)$ and
$T(3,5)$, Proposition \ref{prop::ptk} further implies that
$\operatorname{sg}(K_{-1,0})=0$. Since positive torus knots
are Legendrian simple \cite{etnyre2000knotscontactgeometry}, Corollary \ref{cor:simple} yields
\[
    \operatorname{sg}(K)=0
    \quad\Longleftrightarrow\quad
    \operatorname{tb}(K)+|\operatorname{rot}(K)|\leq -1.
\]

\end{proof}

\FloatBarrier
\section*{Acknowledgments}

The author would like to thank his fiancée, Zajka, for her
unwavering support and encouragement. He is also grateful
to his supervisor, Vera Vértési, for her guidance and
valuable comments on the manuscript, and in particular
for suggesting the alternative proof of
Theorem~\ref{thm::obstruction}.

\section*{Declaration of AI assistance}
The author used ChatGPT to assist with language editing,
exposition, and proofreading. The mathematical results,
constructions, and original arguments are the author's own, except where otherwise acknowledged. The author takes full responsibility for the mathematical content of this manuscript.
\bibliographystyle{alpha}
\bibliography{sample}

\end{document}